\documentclass[a4paper,10pt,reqno, english]{amsart}

\usepackage{amsmath,amssymb,amscd,amsthm,amsfonts}
\usepackage{graphicx,subfigure}
\usepackage{hyperref}
\usepackage{dsfont}
\usepackage[nobysame, alphabetic]{amsrefs}
\usepackage{tikz}
\usepackage[capitalise]{cleveref}
\usepackage{mathrsfs}
\usepackage{enumitem}

\newtheorem{theorem}{Theorem}
\newtheorem{lemma}{Lemma}

\newtheorem{proposition}{Proposition}

\newcommand{\R}{\mathds{R}}

\def\zz{\mathds{Z}}

\def\rr{\mathds{R}}

\newcommand{\FF}{\mathds{F}}

\title{Asymptotically sharp bounds for the number of Tverberg partitions}

\hypersetup{
  pdftitle={Asymptotically sharp bounds for the number of Tverberg partitions},
  pdfauthor={Lopez, Soberon}
}

\author[Lopez]{Aleksey Lopez}\address{University of Michigan, Ann Arbor, MI 48109, United States}
\email{lopezag@umich.edu}

\author[Sober\'on]{Pablo Sober\'on}\address{Baruch College, City University of New York, One Bernard Baruch Way, New York, NY 10010, United States} 
\email{psoberon@gc.cuny.edu}

\thanks{The research of A. Lopez was supported by NSF grant DMS-2349366 and by Jane Street.  The research of P. Sober\'on is supported by NSF CAREER grant DMS-2237324 and a PSC-CUNY Track 1 award.}



\begin{document}

\begin{abstract}
We prove that every affine map from a simplex with ${(d+1)(r-1)+1}$
vertices to $\mathbb{R}^d$ has at least $((r-1)!)^d\exp(-Cdr)$ unordered
Tverberg partitions into $r$ parts, where $C$ is an absolute constant.  The same bound holds for continuous maps when $r$ is a prime power.
This proves the logarithmic
growth predicted by Sierksma's 1979 conjecture. For odd prime powers,
the key step is to turn the Euler-class obstruction into a counting
bound by estimating the rank of a weighted sum of rank-one matrices.
As an application, we obtain a topological first selection lemma
with a constant that decays only exponentially in the dimension.
\end{abstract}

\maketitle

\section{Introduction}

Few results have had as profound an impact as Tverberg's theorem in discrete geometry and topological combinatorics.  It states that \textit{for any set of ${(d+1)(r-1)+1}$ points in $\rr^d$ there exists a partition into $r$ parts whose convex hulls intersect} \cite{Tverberg1966}.  We call such a partition a Tverberg partition.  At this very same threshold,
Sierksma conjectured in 1979 that there are at least $((r-1)!)^d$
such partitions \cite{Sierksma1979}. The gap between the existence of one partition
and the conjectured count has been a central open question in
Tverberg theory \cites{Barany2018, DeLoera2019, Barany2022}.

One of the most important variations of Tverberg's theorem is known as the topological Tverberg theorem.  It states that \textit{if $q$ is a prime power, and $\Delta^{(d+1)(q-1)}$ is a $(q-1)(d+1)$-dimensional simplex, then for every continuous map $f:\Delta^{(q-1)(d+1)}\to \rr^d$ there exist $q$ pairwise disjoint faces of $\Delta^{(q-1)(d+1)}$ whose images intersect.}  This was proved first for $q$ a prime by B\'ar\'any, Shlosman, and Sz\"ucs \cite{Barany1981}, and later for $q$ a prime power by \"Ozaydin and Volovikov \cites{Oza87, Volovikov1996}.  The condition that $q$ must be a prime power cannot be dropped in general, as shown by Frick \cite{Frick:2015wp} (see also \cite{Mabillard2014}).  We can assume without loss of generality that every vertex is used by one of the $q$ faces whose image intersect, so that it induces a partition on the vertices of the simplex.  We also call such partitions Tverberg partitions.  When $f$ is affine, we recover the prime power case of Tverberg's theorem.

%The purpose of this manuscript is to establish that Sierskma's conjecture is asymptotically correct, even in the topological setting as long as $r$ is a prime power.

The only nontrivial cases for which Sierksma's conjecture has been verified are $(d,r) = (2,3)$ by Hell, with an elementary proof by Sober\'on \cite{Hell2008, soberon2026elementary} and $(d,r)=(3,3)$ with a computer-assisted proof by Na \cite{na_2026_23200113}.

Given a continuous map $f:\Delta^{(r-1)(d+1)}\to\rr^d$, denote by $t_r(f)$ the number of Tverberg partitions into $r$ parts it induces in the vertices of $\Delta^{(r-1)(d+1)}$.  To simplify notation, it is easier to work with $\log t_r(f)$ as $\log \left((r-1)!^d\right)= d r \log r - O(dr)$.

The first general lower bound on the number of Tverberg partitions, proved by Vu\v{c}i\'c and
\v{Z}ivaljevi\'c for prime $r$ \cite{Vucic1993}, had leading
term $\frac{d-1}{2}r\log r$ after taking logarithms, for fixed
$d$ as $r\to\infty$. Hell extended the bound to prime powers
\cite{Hell2007}.  Blagojevi\'c and Blagojevi\'c recently extended this lower bound to affine maps for arbitrary \(r\), retaining the leading term \(\frac{d-1}{2}r\log r\) for fixed \(d\) \cite{blagojevic2026number}.  In the plane, a simple argument shows that $4(r-2)!$ partitions are guaranteed
\cite{soberon2026elementary}, giving leading term $r\log r$ (see also Hell's bounds for partitions of $3r$ points in the plane into $r$ overlapping triangles \cite{Hell2008a}).

The conjectured leading term is $dr\log r$. We obtain this term
in every dimension, with a loss of at most $O(dr)$ in the
logarithm. The bound holds for continuous maps when $r$ is a
prime power and for affine maps for every $r$.

\begin{theorem}\label{thm:main}
Let $d,r \ge 2$ be positive integers.  Let $n=(d+1)(r-1)$, $\Delta^n$ be an $n$-dimensional simplex, and $f:\Delta^n \to \rr^d$ be a continuous function.  Let $t_r(f)$ be the number of unordered Tverberg partitions induced by $f$ on the vertices of $\Delta^n$.  If $r$ is a prime power or if $r$
is any integer and $f$ is affine, then
\[
 t_r(f)\ge ((r-1)!)^d \exp(-O(dr)).
\]
\end{theorem}

Sierksma's conjecture would be tight, as there are many examples of sets of $(d+1)(r-1)+1$ points in $\rr^d$ with exactly $(r-1)!^d$ Tverberg partitions into $r$ parts.  These include classic constructions, the unavoidable Tverberg partitions of Bukh, Loh, and Nivasch \cite{Bukh2017}, and White's constructions that can prescribe the sizes of the parts of the partition \cite{White2017}.

The bound is not assuming either variable is fixed.  In particular, if we denote $M_r(d)$ the minimum value of $t_r(f)$ (with $f$ affine if $r$ is not a prime power), then $\log M_r(d) = d r \log r - \Theta (dr)$.

To showcase an application of \cref{thm:main}, we give a new proof of the exponential-in-$d$ part of B\'ar\'any and Kalai's conjecture for the first selection lemma \cite{Barany2022}*{Conj. 7.5}.  The strong version of this conjecture, made earlier by Bukh, Matou\v{e}k, and Nivasch \cite{Bukh2010} has recently been proved by Norin \cite{norin2026sharp}.  The earlier best bounds on this problem were proven by Gromov \cite{Gromov2010}.  Still, it is interesting that the asymptotic version of Sierksma's conjecture is strong enough to imply the exponential bound for the first selection lemma.  Namely, we prove the following.

\begin{theorem}\label{thm:selection}
Let $N\ge d+1$ and let $f\colon\Delta^{N-1}\to\R^d$ be continuous.
Then some point belongs to the images of at least
\[
  \frac{(d+1)!}{4^{d+1}(d+1)^{d+1}}\binom{N}{d+1}
\]
of the $d$-dimensional faces of $\Delta^{N-1}$.
\end{theorem}

Let us explain the main ideas behind our proof of \cref{thm:main}.

\subsection{Proof strategy for \cref{thm:main}}

We split the proof into three cases: when $r$ is the power of an odd prime, when $r$ is a power of two, and when $f$ is affine.  

The case when $r$ is the power of an odd prime is the most delicate part of the proof.  We count ordered Tverberg partitions in which a certain vertex has a fixed label.  We also assume without loss of generality that $f$ has no Tverberg partitions when restricted to a facet of $\Delta^{(d+1)(r-1)}$.

If $r = p^k$, take $G= (\zz_p)^k$ and $n = (r-1)(d+1)$.  The standard application of the test map scheme used to detect Tverberg partitions starts by defining a function

\[
g\colon G^{*(n+1)}\longrightarrow W_r^{\oplus(d+1)},
\qquad
W_r=\{(x_1,\ldots,x_r)\in\rr^r:x_1+\cdots+x_r=0\},
\]
where $G^{*(n+1)}$ is the $(n+1)$-fold join of $G$ and $W_r \subset \rr^r$ is the set of vectors orthogonal to $(1,\dots,1)$ \cite{Blagojevic2017}.  A zero of this map corresponds to a Tverberg partition.  The facets of $G^{*(n+1)}$ correspond to full partitions of the vertices of $\Delta^{n}$.  Then, if we restrict $g$ to the boundary of a facet, since it has no zeros in the boundary, we can normalize it to have its output in the sphere $S(W_{r}^{\oplus (d+1)})$ and compute its degree $h$.  A facet that represents a partition that is not a Tverberg partition will have degree zero.  This assignment of degrees is a representative of the top-dimensional Euler class cocycle of an associated bundle, and the standard approach to prove the topological Tverberg theorem is to show that this Euler class does not vanish (which implies that at least one facet will have non-zero degree).  However, to bound the number of partitions we aim for more.

To count the number of Tverberg partitions, we additionally assign a large rank one matrix $A$ to each partition which does not depend on $f$.  Then we take the sum of weighted matrices $hA$.  Note that each partition that has degree zero contributes $0$ to the sum, so the sum only depends on Tverberg partitions.  We will show that $\sum hA$ has large rank.  Since a rank $m$ matrix cannot be the sum of fewer than $m$ rank $1$ matrices, this will provide a lower bound on the number of Tverberg partitions.

The rank argument is done using a different representative of the Euler class, and we show that the change of representative with certain restrictions preserves enough rank to prove \cref{thm:main}.

The vertex order is fixed throughout. We then independently translate the labels at the non-root vertices to turn the rank estimate into a count of unordered partitions.  The final reshuffling count is interesting on its own; we expand on this in \cref{sec:remarks}, as it improves the bounds of Hell for prime powers $p^k$ when $k \ge 3$ even if we omit the large rank argument.

For powers of two the bound only requires a similar reshuffling argument using a Borsuk--Ulam-type theorem of Turygin \cite{Turygin2007}.

The case for affine functions is building on the ideas of Blagojevi\'c and Blagojevi\'c \cite{blagojevic2026number}.  The goal is to use the computation for the prime case to recover the bounds we proved using the rank argument.  With a naive construction, the Euler class that is at the center of the calculations vanishes.  To circumvent this issue, we construct a particular equivariant map that allows us to reduce the dimension of the problem and avoid the issues with the simple construction.

\subsection{Organization of the paper}

We break the proof of \cref{thm:main} into three main propositions, one for each of the main cases listed above.

In \cref{sec:matrices} we construct the matrices that will be used in the odd prime power case, and in \cref{sec:prime-powers} we prove that bound.  We continue with the shorter proof of the case for powers of two \cref{sec:powers-of-two} and then prove the affine case in \cref{sec:affine}.  We consolidate the proof of \cref{thm:main} in \cref{sec:full-proof}.  We finish with a proof of \cref{thm:selection} in \cref{sec:selection}.

\section{Construction of matrices}\label{sec:matrices}

As mentioned in the introduction, given a partition of the set of $n+1$ vertices of a simplex, we want to assign a matrix of rank at most $1$ to the partition.  We identify the set of vertices with $\{0,1,\dots,n\}$.

To each vertex $i \ge 1$ we assign a label $c_i$, which has one of $r$ possible values.  To vertex $0$, we assign the label $0$.  Then, a partition corresponds to a word $c=(c_1,\dots,c_n)$ of labels.

\subsection{Odd prime case}

Suppose $r=p$ is an odd prime.  We can consider the set of labels to be $\FF_p$.  Then $c \in \FF_p^n$.  Take $a = (p-1)/2$.  Note that $\frac{n}{2} = a(d+1)$

The \textit{weight} of $c$ is defined as
\[
w(c) = \prod_{j=1}^{a(d+1)}(c_{2j-1}-c_{2j}+1).
\]

Now consider all possible monomials in $n$ variables that are of degree at most $a-1$ in each variable and evaluate it in $c$.  Namely,
\[
v(c)=\left(\prod_{i=1}^{n} c_i^{\alpha_i}\right)_{\alpha\in\{0,\ldots,a-1\}^{n}}.
\]
For example, for $p=5$, the column for a single pair of lables $(x,y)$ is $ (1,x,y,xy)^{\top}$.

Then, we define the matrix
\(A(c)=w(c)\,v(c)v(c)^{\mathsf T}\).

One key reason for this choice of matrices is that if we fix every label except one (say, $c_i$) and sum all possible $A(c)$, we get zero.  This is because in the sum
\[
\sum_{c_i \in \FF_p}A(c_1,\dots,c_i,\dots,c_n)=0,
\]
The factors from $w(c)$ that do not contain $c_i$ can be factored out, and the remaining factor is $(x-y+1)$ where one of $x$ or $y$ is $c_i$, which is of degree $1$ in $c_i$.  Every entry of $v(c)v(c)^{\mathsf T}$ is a polynomial of degree at most $2(a-1)=p-3$ in $c_i$.  In other words, we can view each entry of $A(c)$ as a polynomial of degree at most $p-2$ in $c_i$.  Since for each polynomial $P$ of degree at most $p-2$, we have $\sum_{x \in \FF_p}P(x) = 0$ in $\FF_p$, we have the desired sum.

This property, along with additional properties from the precise choice of $w(c)$ will be useful in the main proof.  The weight $w(c)$ is reminiscent of the Vu\v{c}i\'c \v{Z}ivaljevi\'c approach, in which the only partitions they considered were those for which $c_{2j-1}-c_{2j}$ was equal to either $0$ or $1$.  They prove the existence of such a Tverberg partition, and then reshuffling the possible labels gave the desired count.  In our case, more partitions satisfy that $w(c) \neq 0$, which gives us a worse bound from the reshuffling argument.  However, instead of finding a single Tverberg partition we will guarantee we have many.

We first explain the construction when $r$ is an odd prime number, as the construction for odd prime powers will be based on this case and reuse some of its calculations.  The case when $r$ is a power of two will use a construction that does not require the matrices we build.
\subsection{Odd prime power case}

Let $r=p^k$, where $p$ is an odd prime.  We can identify ordered partitions with labelings of the vertices of $\Delta^n$ with labels in $\FF_p^k$.  We also consider only \textit{rooted} partitions, in which vertex $0$ has been given label $0$.

One important simplification is that we are not interested in considering all partitions at once.  We will first construct candidate Tverberg partitions (with labels in $\FF_p^k$) from a $k$-tuple of lists labeled in $\FF_p$.  

The first ingredient we consider is a tuple of $k$ shorter words.  For $i=1,\dots,k$, let $n_i = (d+1)(p-1)p^{i-1}$.  The $i$-th word $c^{(i)}$ will be a rooted word of length $n_i+1$ in $\FF_p$.  In other words, the first entry will be $0$, followed by $n_i$ elements of $\FF_p$.  We can denote $c^{(i)}=(0,c^{(i)}_1,\dots,c^{(i)}_{n_i})$.

Now, $c^{(i)}$ corresponds to a labeling of $\Delta^{n_i}$ with $\FF_p$, and $n = n_1 + \dots + n_k$.  The product $\Delta^{(n_1)}\times \dots \times \Delta^{n_k}$ is $n$-dimensional but not a simplex.  Therefore, one way to extract labelings of $\Delta^n$ from this product is to triangulate it and then use the labelings of the pieces in $\FF_p$ to find a labeling of $\Delta^n$ in $\FF_p^k$.  The process for triangulations of $\Delta^n$ follows the process of Eilenberg--Mac Lane \cite{Eilenberg1953} (see also \cite{DeLoera2010}).  The choice for the dimensions $n_i$ is to make the topological tools work nicely (see, e.g., \cite{Turygin2007}) for a similar approach.

The second ingredient we need is a \textit{schedule}, which is a word of length $n$ with alphabet $\{1,\dots,k\}$ where element $i$ appears exactly $n_i$ times.  In the context of triangulations this is normally called a shuffle, but we will use the word shuffling to describe a different part of the main proof.  If we have our $k$-tuple of shorter words $c^{(1)},\dots, c^{(k)}$ and our schedule, we can construct a labeling of $\Delta^n$ in $\FF_p^k$.  To construct the label of vertex $j$ of $\Delta^n$, look at the first $j$ symbols of the schedule.  If $i$ has appeared $m_i(j)$ times, the label of vertex $j$ will be
\[
(c^{(1)}_{m_1(j)},\dots, c^{(k)}_{m_k(j)}) \in \FF_p^k.
\]

\begin{figure}
    \centering
    \includegraphics[width=0.7\linewidth]{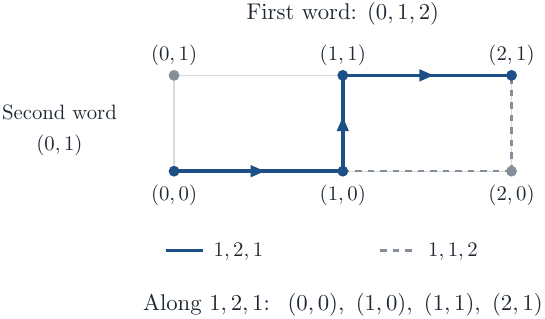}
    \caption{The figure shows how labelings of $\Delta^2$ and $\Delta^1$ in $\FF_3$ together with a schedule give a labeling of $\Delta^3$ in $\FF_3^2$.  A schedule will be a word with two $1$'s and one $2$, which correponds to a path in the grid depicted.  The position of the entry $2$ describes when we take the vertical path.  Following this path in order recovers the labels of the four vertices of $\Delta^3$.}
    \label{fig:schedule}
\end{figure}

We show an example of this process in \cref{fig:schedule}.

We assign one matrix to the tuple of short words, not one matrix to each schedule.

For each short word \(c^{(i)}\), omit its initial zero and apply the odd-prime construction to the remaining \(n_i\) entries, pairing them consecutively. This gives a weight \(w_i\) with \(n_i/2\) factors and a column \(v_i\) with \(a^{n_i}\) entries.  For the whole tuple \(\mathbf c=(c^{(1)},\ldots,c^{(k)})\), multiply the weights, and form a column by taking every product of one entry from each \(v_i\):
\[
w(\mathbf c)=\prod_{i=1}^k w_i,
\qquad
v(\mathbf c)=
\left(\prod_{i=1}^k (v_i)_{\alpha_i}\right)_{\alpha_1,\ldots,\alpha_k}.
\]

As in the prime
case, we set
\[
A(\mathbf c)=w(\mathbf c)\,v(\mathbf c)v(\mathbf c)^{\mathsf T}.
\]
Since $n_1+\cdots+n_k=n$, the column $v(\mathbf c)$ has $a^n$ entries.
The matrix is therefore $a^n\times a^n$, but it still has rank at most
one.

If \(A_i=w_i v_i v_i^{\mathsf T}\) is the matrix for the \(i\)th short word, then
\[
A(\mathbf c)=A_1\otimes\cdots\otimes A_k,
\]
where \(\otimes\) is the Kronecker product. The row \((\alpha_1,\ldots,\alpha_k)\) and column \((\beta_1,\ldots,\beta_k)\) pick out the product of the entries \((A_i)_{\alpha_i,\beta_i}\).

In the proof, the coefficient of $A(\mathbf c)$ is the signed sum of
the winding coefficients of the candidates in its list. If none of
the candidates is a Tverberg partition, this coefficient is zero.
Therefore a lower bound on the rank of the weighted sum gives a lower
bound on the number of tuples whose lists contain a Tverberg
partition.

\section{The odd prime power bound}\label{sec:prime-powers}

The precise version of \cref{thm:main} we prove when $r$ is an odd prime power is the following.

\begin{proposition}\label{prop:main}
Let $p$ be an odd prime, $k,d$ positive integers, and  $r=p^k$.  Let
\(n_i=(d+1)(p-1)p^{i-1}\), and $S=\binom{n}{n_1,\ldots,n_k}$.

Then every continuous $f:\Delta^n\to\R^d$ satisfies
\[
 t_r(f)\ge\frac{(r/4)^n}{(r-1)!\,S}.
 \tag{*}\label{eq:strong}
\]
\end{proposition}

We introduced the matrix construction in the previous section.  We will now take a weighted sum of the matrices constructed with two properties:
\begin{itemize}
    \item a matrix with a non-zero coefficient corresponds to a Tverberg partition and
    \item the weighted sum of the matrices has large rank.
\end{itemize}

\subsection{The winding coefficients}

To build the weighted sum, we first assign a winding coefficient to each full labeling of the
vertices of \(\Delta^n\). We then use the schedules to obtain one
coefficient for each tuple of short words. The useful point is that a
tuple can contribute to the matrix sum only if one of its schedules
gives a Tverberg partition.

Put \(G=\FF_p^k\) and \(K=G^{*(n+1)}\). A vertex of \(K\) is a pair
\((j,c)\), where \(j\in\{0,\ldots,n\}\) is a vertex of \(\Delta^n\)
and \(c\in G\) is its label. We orient the faces of \(K\) by increasing
order of \(j\). The group \(G\) acts by translating all labels by the
same element. Each orbit of facets has a unique representative in
which vertex \(0\) has label \(0\).

We use the test-map construction to detect Tverberg partitions (see, e.g., \cite{Soberon2027}*{Section~4}).
Write a point of $K$ as $\sum_{j=0}^n t_j c_j$, where $t_j$
is the barycentric weight in the $j$th join factor and $c_j\in G$
is its label. Let $x_0,\ldots,x_n$ be the vertices of $\Delta^n$.
For each $c\in G$, put $I_c=\{j:c_j=c\}$ and
$m_c=\sum_{j\in I_c}t_j$. Define
\[
y_c=
\begin{cases}
m_c\left(f\left(\dfrac{1}{m_c}\sum_{j\in I_c}t_jx_j\right),1\right),
  & m_c>0,\\[4pt]
0, & m_c=0.
\end{cases}
\]
Let $(v_c)_{c\in G}$ be the vertices of a regular simplex in $W_r$
centered at the origin, labeled so that translation by $a\in G$
sends $v_c$ to $v_{a+c}$. The test map is
\[
g\colon K\longrightarrow W_r^{\oplus(d+1)},\qquad
g\left(\sum_{j=0}^n t_j c_j\right)=\sum_{c\in G}y_c\otimes v_c.
\]
The map is equivariant because translation permutes the labels,
and it is continuous because $f$ is bounded and $y_c$ tends to
zero as $m_c$ tends to zero. The only linear relation among the
$v_c$, up to a scalar, is $\sum_{c\in G}v_c=0$. Therefore $g$ vanishes
exactly when all the $y_c$ are equal. Their last coordinates then
give $m_c=1/r$ for every $c$, and the first $d$ coordinates give
a common point in the images of the labeled faces. Conversely,
given a common point of those images, choose a preimage in each
face and give it weight $1/r$ to obtain a zero in the
corresponding facet of $K$.

By standard PL approximation and general position, we may assume that the test map \(g\) has no zeros on the boundary of any facet of \(K\). This reduction is valid because there are only finitely many partitions of the original vertex set, and the condition of being a Tverberg partition is closed under uniform convergence of \(f\).  Therefore, we are able to measure the
degree of \(g/\|g\|\) on the boundary of each facet.  If the facet has no zero, then \(g/\|g\|\) extends over the whole facet, so the degree is zero.

For a rooted word \(c\), let \(h(c)\in\FF_p\) be the degree, reduced
modulo \(p\), of the resulting map on the boundary of its facet.
Recall that \(h(c)\ne 0\) implies
that \(c\) gives a Tverberg partition. The degrees are unchanged
under simultaneous translation of the labels, since \(p\) is odd
and the action on the target preserves orientation. On \(K/G\),
they form a cochain representing the Euler class of the test-map
bundle (see, e.g. \cite{Blagojevic2015}*{p. 748}).

Now let \(X_i=\FF_p^{*(n_i+1)}\), and consider the product
\(X_1\times\cdots\times X_k\). We triangulate each product of faces
using the schedules described in the previous section. The map to
\(K\) sends a product vertex with positions \(j_1,\ldots,j_k\) and
labels \(c_1,\ldots,c_k\) to the vertex with position
\(j_1+\cdots+j_k\) and label \((c_1,\ldots,c_k)\). On the simplex
corresponding to a schedule, this gives exactly the labeling
constructed in the previous section.

The key is that one tuple of short words gives one product cell, but each schedule gives just one simplex inside that cell. We want a single winding coefficient for the whole cell, so we add the coefficients of its simplices with their orientation signs.

If \(\mathbf c\) is a tuple of short words and \(c(\mathbf c,s)\)
is the full word given by schedule \(s\), the coefficient of
\(A(\mathbf c)\) is therefore
\[
H(\mathbf c)=\sum_s \operatorname{sgn}(s)\,h(c(\mathbf c,s)),
\]
where the sign compares the order of the steps in \(s\) with the
order in which all steps in the first factor come first, then all
steps in the second factor, and so on. In other words, \(H\) is the
pullback of \(h\) to the product: to evaluate it on a product cell,
we add the values on its simplices with their orientation signs.
In particular, if \(H(\mathbf c)\ne0\), at least one of its schedules
gives a Tverberg partition.

Write \(B_i=X_i/\FF_p\), where \(\FF_p\) translates all labels in the \(i\)-th word. The schedule construction gives a map
\[
\bar m\colon B_1\times\cdots\times B_k\longrightarrow K/G.
\]
The map goes from short words to full words; the cohomology class goes the other way:
\[
[H]=\bar m^{*}[h]\in H^n(B_1\times\cdots\times B_k;\FF_p).
\]

The reason for passing to the product is that its factor dimensions
allow us to compute the class of \(H\), even though the coefficients
of \(H\) themselves depend on \(f\).  The dimensions \(n_i\) were chosen so that only one term in the Euler-class product survives on \(B_1\times\cdots\times B_k\). We now identify that term.

\subsection{The Euler class and its representative}

Rather than compute the coefficients of \(H\) one at a time, we
look for a compact description of its cohomology class. The schedules
give a map from \(B_1\times\cdots\times B_k\) to \(K/G\), and the
class of \(H\) is the Euler class of the test-map bundle pulled back
along this map, up to sign. We use the Bockstein homomorphism to describe the degree-two classes
that enter the Euler-class calculation, as in
\cite{Soberon2027}*{Section~3}. The short exact sequence
\[
0\longrightarrow \FF_p \xrightarrow{\times p} \zz_{p^2}
\longrightarrow \FF_p \longrightarrow 0,
\]
where the second map is reduction modulo \(p\), induces a
homomorphism \(\beta\colon H^1(X;\FF_p)\to H^2(X;\FF_p)\).
To compute \(\beta(e)\), choose a cocycle \(a\) representing \(e\)
and lift it to a \(\zz_{p^2}\)-valued cochain \(\widetilde a\).
Since \(a\) is a cocycle, \(\delta\widetilde a\) is divisible by
\(p\). Write \(\delta\widetilde a=pb\), where \(b\) is an
\(\FF_p\)-valued \(2\)-cocycle. Then \(\beta(e)=[b]\).

For each \(i\), let \(e_i\in H^1(B_i;\FF_p)\) be the class of the
cyclic cover \(X_i\to B_i\), and set \(t_i=\beta(e_i)\). We also
write \(t_i\) for its pullback to \(B_1\times\cdots\times B_k\).

\begin{lemma}\label{lem:euler-product}
There exists a nonzero \(\eta\in\FF_p\) such that
\[
[H]=\eta\,t_1^{n_1/2}\cdots t_k^{n_k/2}
\qquad\text{in }H^n(B_1\times\cdots\times B_k;\FF_p).
\]
\end{lemma}

\begin{proof}
The equivariant map from \(X_1\times\cdots\times X_k\) to \(K\)
identifies the pullback of the cover \(K\to K/G\) with the product
cover. Therefore the pulled-back test-map bundle is the bundle over
\(B_1\times\cdots\times B_k\) associated to this product cover by
the representation \(W_r^{\oplus(d+1)}\).

The product cover has coordinate classes \(e_1,\ldots,e_k\), pulled
back from the factors. A character \(a=(a_1,\ldots,a_k)\) of \(G\)
gives the degree-one class \(a_1e_1+\cdots+a_ke_k\).
Since \(p\) is odd, the reduced real regular representation \(W_r\)
has one rotation plane for each pair \(\{a,-a\}\) of nonzero
characters \cite{Turygin2007}*{Lemma~3.1}.
With the orientation corresponding to \(a\), the mod-\(p\) Euler
class of this plane bundle is the Bockstein of the character class
\cite{Soberon2027}*{Section~4}. By linearity, this is
\[
\beta(a_1e_1+\cdots+a_ke_k)=a_1t_1+\cdots+a_kt_k.
\]
Multiplying these Euler classes and counting the \(d+1\) copies of
\(W_r\), we obtain
\[
[H]=\pm\prod_{\{a,-a\}}
       (a_1t_1+\cdots+a_kt_k)^{d+1},
\]
where we choose one representative \(a\) from each pair. The
character product and the choice of factor dimensions follow the
same idea as in Turygin's Borsuk--Ulam theorem for products
\cite{Turygin2007}*{proof of Theorem~1.4}.

Since \(\dim B_i=n_i\), we have \(t_i^{n_i/2+1}=0\). The total
cohomological degree is \(n=\sum_i n_i\), so a term can survive
only if it uses \(t_i\) exactly \(n_i/2\) times for each \(i\).

To obtain this monomial, start with \(t_k\) and work backward.
At step \(i\), the factors from characters with a nonzero
coordinate beyond \(i\) have already been used. Among the
remaining characters, exactly \((p-1)p^{i-1}\) have \(a_i\ne0\):
there are \(p-1\) choices for \(a_i\) and \(p^{i-1}\) choices
for the preceding coordinates. After pairing \(a\) with \(-a\)
and counting the \(d+1\) copies of each plane, this gives exactly
\(n_i/2\) remaining linear factors containing \(t_i\). We must
take the \(t_i\) term from every one of them. This determines a
unique choice in the expansion, and all the selected coefficients
are nonzero in \(\FF_p\). Their product, including the overall
sign, is the desired \(\eta\).
\end{proof}

To obtain a cochain representing \(t_i^{n_i/2}\), we first compute
a representative of \(t_i=\beta(e_i)\) on the triangles of \(B_i\).
We then take its cup power.

Choose the sign of the cover class \(e_i\) so that it is represented
by the \(1\)-cocycle that assigns \(u-x\) to an edge whose labels,
in increasing order of position, are \(u,x\). This difference
does not depend on the choice of lift of the edge to \(X_i\),
since changing the lift translates both labels by the same element.

For \(z\in\FF_p\), write \([z]\) for its representative in
\(\{0,\ldots,p-1\}\). Lift the edge cocycle by assigning
\([u-x]\) to the same edge. On a triangle with labels \(u,x,y\)
in increasing order of position, the coboundary of this lift is
\([x-y]-[u-y]+[u-x]\). Dividing by \(p\), we obtain
\[
\omega(u,x,y)=\frac{[u-x]+[x-y]-[u-y]}{p}.
\]
The numerator is \(0\) or \(p\), according to whether adding
\([u-x]\) and \([x-y]\) gives a carry modulo \(p\).
By the definition of the Bockstein, \(\omega\) reduced modulo
\(p\) represents \(t_i\).

Let \(b_i\) be the cup power \(\omega^{\smile n_i/2}\) on \(B_i\).
The cup-product formula for ordered simplices
\cite{Hatcher2002}*{Section~3.2} gives
\[
 b_i(x_0,\ldots,x_{n_i})
 =\prod_{j=1}^{n_i/2}
   \omega(x_{2j-2},x_{2j-1},x_{2j}).
\]
Therefore \(b_i\) represents \(t_i^{n_i/2}\). Notice that two consecutive
triangles share a vertex, so the factors in this formula still
depend on one another.

It follows from \cref{lem:euler-product} that
\[
 H-\eta\,(b_1\times\cdots\times b_k)
\]
is a coboundary. On a tuple of short words, the product cochain
\(b_1\times\cdots\times b_k\) takes the product of the values of
the \(b_i\) on the individual words. We next compare the matrix
sum for this explicit cochain with the matrix sum for \(H\).

\begin{lemma}\label{lem:explicit-matrix-sum}
Let \(A(x,y)\) be the matrix obtained by applying the two-label
construction with weight \(x-y+1\).  For \(u\in\FF_p\), put
\[
Q(u)=\sum_{x,y\in\FF_p}\omega(u,x,y)A(x,y).
\]
This matrix is independent of \(u\). Writing \(Q\) for its
common value, we have
\[
\sum_{\mathbf c}(b_1\times\cdots\times b_k)(\mathbf c)\,
A(\mathbf c)=Q^{\otimes n/2}.
\]
\end{lemma}

\begin{proof}
We first evaluate the weighted sum for the representative
\(b_1\times\cdots\times b_k\). The matrices and the coefficients
both factor over the short words, so it is enough to work with
one factor \(B_i\). Within a short word, the matrix also factors
over consecutive pairs of non-root labels. The coefficient \(b_i\)
does not immediately factor over those pairs, since each triangle
uses the last label of the preceding pair. We show that this
dependence disappears when we sum.

Write \(A(x,y)\) for the matrix obtained by applying the construction
to two labels \(x,y\in\FF_p\), with the single weight factor
\(x-y+1\). Recall that the sum of \(A(x,y)\) over either label, with
the other fixed, is zero. In particular, in a sum over \(x,y\), a
coefficient depending only on \(x\), or only on \(y\), gives zero.

For a fixed \(u\in\FF_p\), consider
\[
Q(u)=\sum_{x,y\in\FF_p}\omega(u,x,y)A(x,y).
\]
We claim that \(Q(u)=Q(0)\). Indeed, the \([x-y]\) term in the
formula for \(\omega\) is the same for both starting labels. More
explicitly, put
\[
D_u(z)=\frac{[u-z]-[-z]-[u]}{p}.
\]
The numerator is divisible by \(p\), so this quotient is taken
over the integers. Subtracting the two formulas gives
\[
\omega(u,x,y)-\omega(0,x,y)=D_u(x)-D_u(y).
\]
After reduction modulo \(p\), each term on the right contributes
zero to the matrix sum, by the cancellation above. This proves
the claim.

Write \(Q=Q(0)\). Now sum first over the last two labels of a
rooted word \((0,x_1,\ldots,x_{n_i})\). Only the last triangle
coefficient and the last matrix factor depend on these labels,
so their sum contributes a factor \(Q\), independently of the
preceding label. Repeating this from right to left gives
\[
\sum_{x_1,\ldots,x_{n_i}\in\FF_p}
 b_i(0,x_1,\ldots,x_{n_i})A(0,x_1,\ldots,x_{n_i})
 =Q^{\otimes n_i/2},
\]
where \(A\) ignores the initial zero, as in the construction.
Taking the Kronecker product over \(i\), we obtain
\[
\sum_{\mathbf c}(b_1\times\cdots\times b_k)(\mathbf c)\,
A(\mathbf c)=Q^{\otimes n/2}.
\]

\end{proof}

Therefore the explicit representative reduces the calculation to the
same two-label matrix in every pair of positions. It remains to
determine how much of its rank survives when we replace this
representative by the one coming from the test map.

\subsection{The rank bound}

The preceding lemma gives a matrix that we can compute. We want
to use that computation to bound the rank of the sum with
coefficients \(H\). The difference between the two sums, after
multiplying the explicit representative by \(\eta\), comes from
a coboundary. We will take linear combinations of rows and columns
for which this difference vanishes. Then we will show that the
matrix obtained from the explicit representative still has large
rank after taking these combinations.

Recall that the rows and columns of \(A(c)\) are indexed by
monomials. For a short word with \(m\) non-root labels, let
\(\mathcal P_m\) be the space spanned by these monomials, that is,
the polynomials of degree at most \(a-1\) in each variable.
A polynomial \(P\in\mathcal P_m\) specifies a linear combination
of the rows: use the coefficient of each monomial in \(P\) as
the coefficient of the corresponding row. In the same way a
polynomial \(R\in\mathcal P_m\) specifies a combination of the
columns. Since the entry indexed by monomials \(M,N\) is
\(w(c)M(c)N(c)\), the entry obtained from these two combinations is
\[
w(c)P(c)R(c).
\]
Therefore choosing a subspace of polynomials for the rows and another
for the columns means taking these combinations for a basis of
each subspace. The resulting matrix has rank no larger than the
original one.

We will use the same observation twice in the following lemma:
if \(P\in\FF_p[X]\) has degree at most \(p-2\), then
\(\sum_{x\in\FF_p}P(x)=0\) in \(\FF_p\). When we omit a
non-root vertex, we sum over the label of that vertex. When
we omit the root, we instead sum over all simultaneous
translations of the remaining labels.

Let \(U_m\) be the subspace of \(\mathcal P_m\) consisting of
polynomials \(P\) for which \(P(c+j)\) has degree at most \(a\)
in \(j\), for every \(c\).  Here the degree is that of the unique polynomial of degree at most \(p-1\) representing the function on \(\FF_p\). Define \(V_m\) in the same way, with
degree at most \(a-1\) in $j$. Here \(c+j\) means adding \(j\) to every
non-root label. We use \(U_m\) for the row combinations and
\(V_m\) for the column combinations.

\begin{lemma}\label{lem:coboundary-cancellation}
For any top-dimensional coboundary on \(B_1\times\cdots\times B_k\),
its matrix sum is zero after we restrict the row and column
coefficients in each short word to \(U_{n_i}\) and \(V_{n_i}\),
respectively.
\end{lemma}

\begin{proof}
Each term of a coboundary is obtained by omitting one vertex
in one of the short words. If the omitted vertex is not the
root, the coefficient on that face does not depend on the
omitted label. Summing over that label gives zero by the
one-label cancellation from the matrix construction. This
remains true when we take linear combinations of the entries.

If we omit the root, there is no longer a fixed label in that
word. All the words \(c+j\) give the same face in the quotient
\(B_i\), so the coefficient on that face is constant over
these shifts. The weight \(w(c)\) is also constant, since it
depends only on differences. The remaining factor
\(P(c+j)R(c+j)\) has degree at most \(a+(a-1)=p-2\) in \(j\),
so its sum is zero. This is why we use different degree bounds:
allowing degree \(a\) for both would permit degree \(p-1\),
where the power sum need not vanish.
\end{proof}

We now estimate the rank of the explicit matrix with these same
row and column choices. We first check that the two-label matrix
\(Q\) is nonsingular before making any restriction.

\begin{lemma}\label{lem:two-label-nonsingular}
The matrix \(Q\) is nonsingular. Its bilinear form on
\(\mathcal P_2\) is invariant under simultaneous translation
of the variables in both arguments.
\end{lemma}

\begin{proof}
The matrix \(Q(u)\) in the proof of
\cref{lem:explicit-matrix-sum} is independent of \(u\). Taking
\(u=-1\), we have \([-1-x]=p-1-[x]\), so
\(\omega(-1,x,y)=1\) exactly when \([x]<[y]\). The bilinear
form of \(Q\) is therefore
\[
\langle P,R\rangle
=\sum_{0\le x<y<p}(x-y+1)P(x,y)R(x,y).
\]
Translating both arguments by \(1\) amounts to reindexing the
labels in the sum and changing the starting label in the carry.
The weight does not change, and independence of the starting
label gives the asserted invariance.

To prove nonsingularity, we first use translation invariance
to show that if the kernel is nonzero, it contains a nonzero
polynomial of the form \(F(x-y)\), where \(\deg F\le a-1\).
We then choose column polynomials that force \(F\) to vanish
at \(a\) distinct points, a contradiction.

Suppose there is a nonzero \(P\) that pairs to zero with every
\(R\). Since translation preserves this kernel, so does taking
a difference under translation by \(1\). In characteristic
\(p\), the \(p\)-th iterated difference is zero: if \(\tau\)
is translation by \(1\), then \((\tau-I)^p=\tau^p-I=0\).
Taking the last nonzero iterated difference, we may therefore
assume that \(P\) is invariant under translation. Translating
\((x,y)\) by \(-y\), we get \(P(x,y)=F(x-y)\) on the grid,
where \(F(X)=P(X,0)\) has degree less than \(a\).

We use the column polynomials to test \(F\) at one difference
at a time. Write \(z=p-1-y\), so that the least residue of
\(x-y\) in the sum is \(t=x+z+1\). The weight vanishes at
\(t=p-1\). For \(j=a-1,\ldots,0\), take
\[
R_j(X,Y)=\binom{X}{a-1}\binom{-Y-1}{j}.
\]
Only pairs with \(x\ge a-1\) and \(z\ge j\) contribute, so
\(t\ge a+j\). At \(t=a+j\) there is only one such pair, and
\(R_j\) has value \(1\) there. Starting with \(j=a-1\) and
working downward, the terms with larger \(t\) have either zero
weight or a value of \(F(t)\) already known to be zero. Hence
\[
0=\langle P,R_j\rangle=(a+j+1)F(a+j).
\]
This gives \(a\) roots of \(F\), so \(F=0\). Since evaluation
on the grid is injective for polynomials of degree less than
\(p\) in each variable, this contradicts \(P\ne0\).
\end{proof}

Since \(Q\) is nonsingular, so is \(Q^{\otimes m/2}\). What we need, however, is the rank after imposing the row and column restrictions of \cref{lem:coboundary-cancellation}. These restrictions concern a common shift of all labels in the word, so we cannot apply them separately to the factors \(Q\).

\begin{lemma}\label{lem:restricted-rank}
Let \(m\) be even. The bilinear form on
\(\mathcal P_m\times\mathcal P_m\) represented by
\(Q^{\otimes m/2}\) has rank at least \((p/4)^m\) when
restricted to \(U_m\times V_m\).
\end{lemma}

\begin{proof}
We first describe the degree conditions in terms of successive
differences. On \(\mathcal P_m\), let \(\tau\) translate every
variable by \(1\), and put \(T=\tau-I\). For \(j\) represented
by an integer in \(\{0,\ldots,p-1\}\),
\[
P(c+j)=\sum_{\ell=0}^{p-1}\binom{j}{\ell}(T^\ell P)(c).
\]
The binomial polynomials have distinct degrees from \(0\) to
\(p-1\). Therefore \(P(c+j)\) has degree at most \(a\) for every
\(c\) exactly when \(T^{a+1}P=0\). Likewise the column space
is \(\ker T^a\).

By \cref{lem:two-label-nonsingular}, the form of
\(Q^{\otimes m/2}\) is nonsingular and invariant under
translation. The rank of its restriction is the dimension of
the allowed row space minus the dimension of the allowed rows
that pair to zero with every allowed column. To identify these
rows, note that moving a translation from the row argument to
the column argument reverses its direction. Therefore moving \(T\)
across the pairing replaces it by
\(\tau^{-1}-I=-\tau^{-1}T\). It follows that every polynomial
in \(T^a\mathcal P_m\) pairs to zero with \(\ker T^a\).
By nonsingularity, the space of all polynomials pairing to zero
with \(\ker T^a\) has codimension \(\dim\ker T^a\), so it is
exactly \(T^a\mathcal P_m\). Also,
\(T^a\mathcal P_m\subseteq\ker T^{a+1}\), since \(2a+1=p\)
and \(T^p=0\). The rank we want is therefore
\[
\dim\ker T^{a+1}-\dim T^a\mathcal P_m.
\]

This difference can be computed on each Jordan block of \(T\).
A block of size \(s\) contributes \(\min(a+1,s)\) allowed row
directions, of which \(\max(0,s-a)\) pair to zero with every
allowed column. Its contribution to the rank is therefore
\[
\min(a+1,s)-\max(0,s-a)=\min(s,p-s).
\]
We do not need to find the blocks individually. It is enough
to give them smaller weights whose sum is easy to follow under
tensor products.

Write \(J_s\) for a space on which translation is one unipotent
block of size \(s\). The one-variable polynomial space is
\(J_a\), since the \((a-1)\)-st difference of \(X^{a-1}\) is
\((a-1)!\). Therefore \(\mathcal P_m=J_a^{\otimes m}\).
The starting point for the weights is the rule
\[
J_2\otimes J_s\simeq J_{s-1}\oplus J_{s+1}\quad(1\le s<p),
\qquad
J_2\otimes J_p\simeq J_p\oplus J_p,
\]
with \(J_0=0\); see \cite{Benson2020}*{Theorem~10.1}.

Since tensoring with \(J_2\) replaces a block by its two
neighbors, choose weights for which adding the weights of
the two neighbors multiplies the original weight by a constant.
Take a positive eigenvector \(q_1,\ldots,q_{p-1}\) of the
adjacency matrix of the path on \(1,\ldots,p-1\), with
\(q_1=1\) and \(q_0=q_p=0\). Its equations are
\[
q_{s-1}+q_{s+1}=\lambda q_s.
\]
The weights are symmetric under \(s\mapsto p-s\), and summing
the equations gives \(\lambda<2\). The successive differences
\(q_s-q_{s-1}\) therefore decrease, from \(1\) at the start
to \(0\) at \(s=a+1\). In particular \(q_s\le\min(s,p-s)\).
On this first half of the path, \(q_s\) is increasing, so the
changes in the successive differences, \((\lambda-2)q_s\),
are decreasing. The differences therefore lie above the line
joining \(1\) to \(0\), and
\[
q_a\ge\sum_{s=1}^{a}\left(1-\frac{s-1}{a}\right)
=\frac{a+1}{2}>\frac p4.
\]

Give a space the sum of its block weights. By the tensor rule,
tensoring with \(J_2\) multiplies this sum by \(\lambda\).
For a fixed space, the weights of its tensor products with
\(J_1,J_2,\ldots,J_a\) therefore obey the same recurrence as
the \(q_s\), starting with the weight of the space at \(s=1\).
In particular, tensoring with \(J_a\) multiplies the weight
by \(q_a\). Thus the weight of \(\mathcal P_m\) is \(q_a^m\).
Each block weight is at most the contribution of that block
to the rank, so the rank is at least \((p/4)^m\).
\end{proof}

We now use the row and column choices separately in each short
word. Since \(H-\eta(b_1\times\cdots\times b_k)\) is a
coboundary, \cref{lem:coboundary-cancellation} lets us replace
\(H\) by the explicit representative times \(\eta\) in the
restricted matrix sum. By \cref{lem:explicit-matrix-sum}, this
restricted sum is a nonzero scalar times the Kronecker product
of the restricted matrices for the individual words. By
\cref{lem:restricted-rank}, its rank is at least
\[
\prod_{i=1}^k(p/4)^{n_i}=(p/4)^n.
\]
Each individual matrix still has rank at most one after taking
linear combinations of its rows and columns. Thus at least
\((p/4)^n\) tuples have \(H(\mathbf c)\ne0\).

\subsection{Proof of \cref{prop:main}}

We now have all the ingredients needed to prove \cref{prop:main}.
First, the explicit Bockstein cocycles give a tensor product of
copies of the nonsingular matrix \(Q\). After restricting the
row and column spaces, the coboundary cancels, so this matrix
agrees up to a nonzero scalar with the restricted matrix from
the winding coefficients. The rank bound shows that we have
retained enough rank to count many tuples whose lists contain
a Tverberg partition. We then reshuffle the labels to account
for partitions appearing in several lists, and pass from
rooted labelings to unordered partitions.

\begin{proof}[Proof of \cref{prop:main}]
We first count tuples of short words whose lists contain a
Tverberg partition. Restrict the pairing in each short word
to \(U_{n_i}\times V_{n_i}\). Since
\(H-\eta(b_1\times\cdots\times b_k)\) is a coboundary,
\cref{lem:coboundary-cancellation} allows us to replace \(H\)
by \(\eta(b_1\times\cdots\times b_k)\) in the restricted sum.
By \cref{lem:explicit-matrix-sum}, the resulting matrix is
\(\eta\) times the tensor product of the restricted matrices
for the individual words. By \cref{lem:restricted-rank}, its
rank is at least
\[
\prod_{i=1}^k (p/4)^{n_i}=(p/4)^n.
\]
Each summand has rank at most one, also after restriction.
Therefore at least \((p/4)^n\) tuples have nonzero coefficient
\(H(\mathbf c)\).

Different tuples may give the same Tverberg partition. To
account for this, we reshuffle the full labelings. At each
non-root vertex \(j\), independently choose a uniform
\(\gamma_j\in G\) and replace its label \(c_j\) by
\(c_j+\gamma_j\). Leave the root unchanged. This gives an
equivariant simplicial automorphism of \(K\), so the induced
map on \(K/G\) preserves the Euler class of the test-map
bundle: its pullback of the cover \(K\to K/G\) is isomorphic
to the original cover. Thus if we use the winding coefficient
of each reshuffled candidate in the signed sum defining
\(H(\mathbf c)\), the resulting cochain has the same class
as \(H\). The rank argument therefore gives at least
\((p/4)^n\) tuples with nonzero coefficient for every
reshuffling.

For a fixed tuple and a fixed schedule, the reshuffled
candidate is uniform among the \(r^n\) rooted full labelings.
Of these, exactly \((r-1)!\,t_r(f)\) give Tverberg partitions:
the part containing vertex \(0\) has label \(0\), and we
can assign the remaining labels in \((r-1)!\) ways. A tuple
can have nonzero coefficient only if at least one of its
\(S\) schedules gives a Tverberg partition after reshuffling.
Thus the probability that a fixed tuple has nonzero
coefficient is at most
\[
S\,\frac{(r-1)!\,t_r(f)}{r^n}.
\]
There are \(p^{n_1+\cdots+n_k}=p^n\) tuples of short words.
Comparing the expected number with nonzero coefficient to
the lower bound that holds for every reshuffling gives
\[
(p/4)^n
\le p^n S\,\frac{(r-1)!\,t_r(f)}{r^n}.
\]
Rearranging yields \eqref{eq:strong}.
\end{proof}

\section{The powers of two bound}\label{sec:powers-of-two}

For powers of two, we obtain a slightly better bound than \cref{prop:main}.  The proof for this case is much simpler, as we do not need to construct matrices or keep track of their rank.  In the proof of \cref{prop:main}, the rank calculations give us a factor of $(p/4)^n$.  Therefore, without that factor, the numerator in \cref{prop:main} would be $(r/p)^n$.  When $p=2$, that is already $r/2$ instead of $r/4$, so we might expect to obtain a better bound, which is exactly what we prove below.

\begin{proposition}\label{prop:main-even}
Let $k,d$ positive integers and  $r=2^k$.  Let
$n=(d+1)(r-1)$, \(n_i=(d+1)2^{i-1}\), and $S=\binom{n}{n_1,\ldots,n_k}$.  Then every continuous $f:\Delta^n\to\R^d$ satisfies
\[
 t_r(f)\ge\frac{(r/2)^n}{(r-1)!\,S}.
 \label{eq:strong-even}
\]
\end{proposition}

To prove \cref{prop:main-even}, we use the following specialization of a theorem of Turygin.

\begin{theorem}[Turygin 2007 \cite{Turygin2007}]
Let $m,k$ be positive integers and let $G=\FF_2^k$ act on
\[
S^m\times S^{2m}\times\cdots\times S^{2^{k-1}m}
\]
by the antipodal action in each coordinate. Then every continuous
map from this product to $\R^m$ is constant on some $G$-orbit.
\end{theorem}

\begin{proof}[Proof of \cref{prop:main-even}]
Put $G=\FF_2^k$, $K=G^{*(n+1)}$, and
$X_i=\FF_2^{*(n_i+1)}$. Each $X_i$ is the boundary of a
cross-polytope of dimension $n_i+1$, and translation of the labels
by $1$ is the antipodal action. The schedule construction gives
a $G$-equivariant map
\[
m\colon X_1\times\cdots\times X_k\longrightarrow K.
\]

As in the odd prime power case, a reshuffling is given by
$\gamma=(\gamma_1,\ldots,\gamma_n)\in G^n$. Let $\rho_\gamma$
add $\gamma_j$ to the label at vertex $j$ and leave the label at
vertex $0$ unchanged. This commutes with the action of $G$, so
$g\circ\rho_\gamma\circ m$ is equivariant.

View the value of this map as a list of $r$ vectors in $\R^{d+1}$,
indexed by $G$, whose sum is zero. Apply Turygin's theorem to the
map that takes the vector indexed by $0$. By equivariance, the
values of this vector along an orbit give all $r$ vectors at the
starting point. On the orbit supplied by the theorem, these
vectors are equal and sum to zero, so they are all zero.
Thus for every reshuffling some tuple of short words and some
schedule give a Tverberg partition.

There are $2^n$ tuples of short words and $S$ schedules. For a
fixed tuple and schedule, a uniform random choice of $\gamma$
makes the resulting rooted word uniform among the $r^n$ rooted
words. Exactly $(r-1)!t_r(f)$ of these are Tverberg labelings:
the part containing vertex $0$ has label $0$, and the other parts
can be labeled in any order. Therefore the expected number of
successful tuple--schedule pairs is
\[
2^n S\frac{(r-1)!t_r(f)}{r^n}.
\]
Every reshuffling has at least one successful pair, so this
quantity is at least $1$. This gives the desired bound.
\end{proof}

\section{The proof for affine maps and arbitrary $r$}\label{sec:affine}

The goal of this section is to bound the number of Tverberg partitions for affine maps without any conditions on $r$.

When $r=p$ is an odd prime, a labeling is already a single word in
$\FF_p$. Its first entry is $0$, and its remaining $n$ entries
specify the labels of the other vertices. There is no product
to triangulate, so we do not need schedules or short words in this case.  We will use the computations for the prime case in \cref{sec:prime-powers} for this section.

For an affine map, we can use the odd-prime rank argument even when
$r$ is not a prime power. We choose an odd prime $p$ close to $r$
and let the cyclic group permute $p$ labels while leaving the
others fixed. When $p<r$, this action fixes some nonzero vectors
in the target of the test map: cycling the $p$ moving labels
does nothing to a vector whose entries at those labels are all
equal. Such a vector gives a nowhere-zero section of the
test-map bundle, so its Euler class vanishes.

To get around this, we use a disk in the subspace of vectors
fixed by the group. Think of a point on the boundary of the disk
as specifying an outward direction. We use affine separation
to choose the labels on the boundary so that the test map can be
deformed to point inward without passing through zero. The idea
of using a direction fixed by the group to choose allowable labels
comes from Blagojevi\'c and Blagojevi\'c
\cite{blagojevic2026number}.

For each rooted word in the moving labels, we take the product
of its facet with the disk and assign a degree to this product
cell. The inward boundary condition makes the disk contribute
only a sign. The resulting cochain therefore represents, up to
sign, the Euler class for the $p$ moving labels. We can then use
the odd-prime rank argument to show that many of the product
cells give a Tverberg partition after reshuffling.

The precise version we prove is the following.

\begin{proposition}\label{prop:affine}
Let $d\ge 1$ and $r\ge 3$ be integers, and let $p\le r$ be an
odd prime. Put $n=(d+1)(r-1)$ and $m=(d+1)(p-1)$.
Then every affine map $f\colon\Delta^n\to\R^d$ satisfies
\[
t_r(f)\ge
\frac{(p/4)^m}{(p-1)!\binom{r}{p}\binom{n}{m}}.
\]
\end{proposition}

If $p=r$, the proposition is the odd-prime case of
\cref{prop:main}, so assume $p<r$. Write $x_j=f(j)$ for
$j=0,\ldots,n$. By standard approximation arguments, we may assume that the $x_j$ are in strong general
position.

We use two consequences of general position. If $r$ disjoint
nonempty sets of vertices $P_1,\ldots,P_r$ give faces whose images
intersect, then
\[
 n+1=r(d+1)-d
 \le \sum_{i=1}^r\min\{|P_i|,d+1\}
 \le \sum_{i=1}^r |P_i|\le n+1.
\]
The first inequality follows because the codimensions of their
affine spans sum to at most $d$. Thus every vertex is used and
every part has at most $d+1$ vertices.

Let $L$ be the set of $r$ labels, and identify $p$ of them with
$\FF_p$. Let $G=\FF_p$ act by translation on those labels and
fix the others. We call the labels in $\FF_p$ the moving labels.

Let $(v_c)_{c\in L}$ be the vertices of a regular simplex centered
at the origin in $W_r\cong\R^{r-1}$. We identify the action on
$W_r$ with the action that permutes these vertices according to
their labels. In particular, $\sum_{c\in L}v_c=0$.

Define the test map
\[
 F\colon L^{*(n+1)}\longrightarrow \R^{d+1}\otimes W_r
\]
by setting $F(j,c)=(x_j,1)\otimes v_c$ on the vertices and
extending affinely over each face. As before, a zero of $F$
gives a Tverberg partition.  This is the standard Sarkaria tensoring technique, as per the simplification by B\'ar\'any and Onn \cites{Sarkaria1992, Barany1997}.  Since every such partition uses
all $n+1$ vertices, $F$ is nonzero on the proper skeleton of
$K=L^{*(n+1)}$.

Write the target as $V\oplus U$, where $U$ is the subspace fixed
by $G$ and $V$ is its orthogonal complement. The space $V$ is
the usual test-map target for the $p$ moving labels, of dimension
$m$, and $\dim U=n-m$. Let $D$ be the unit disk in $U$, and put
$X=\FF_p^{*(m+1)}$. A facet of $X$ is a word
$(c_0,\ldots,c_m)$ in the moving labels, one for each position
$0,\ldots,m$. In each orbit we choose the representative with
$c_0=0$. These rooted words index the top cells of $X/G$.

For $\gamma=(\gamma_0,\ldots,\gamma_n)\in\FF_p^{n+1}$, let
$\rho_\gamma$ add $\gamma_j$ to a moving label at vertex $j$
and leave the other labels unchanged.

\begin{lemma}\label{lem:affine-disk}
There is a $G$-equivariant map $\Phi\colon X\times D\to K$
with the following property. For every $\gamma$, the degrees of
$F\circ\rho_\gamma\circ\Phi$ on the boundaries of the product
cells $\sigma\times D$, where $\sigma$ runs over the facets of $X$,
give a cochain on $X/G$ representing, up to sign, the Euler class
of the bundle associated to $V$. A nonzero coefficient means
that at least one simplex of $\sigma\times D$ gives a Tverberg
partition after reshuffling.
\end{lemma}

The role of the disk is to account for the fixed directions.
We choose $\Phi$ so that, even after reshuffling, the test map on
$X\times\partial D$ can be deformed to $(x,y)\mapsto(0,-y)$
without passing through zero. The map $y\mapsto-y$ on the disk
has degree $\pm1$, so the disk contributes only a sign. The
remaining contribution is the Euler class for the moving labels,
which is the one we used in the odd-prime case.

\begin{proof}
Triangulate $\partial D$ finely, take its barycentric subdivision,
and cone it to the center of $D$. Give the center position $0$.
Give a boundary vertex position $1$ plus the dimension of the
face whose barycenter it is. The positions in each top simplex
of $D$ then run from $0$ to $n-m$.

In the product of a facet of $X$ and a top simplex of $D$, the
vertices are indexed by pairs $(i,j)$, with $0\le i\le m$ and
$0\le j\le n-m$. Triangulate this product by taking one simplex
for each path from $(0,0)$ to $(m,n-m)$ that increases one
coordinate by one at each step. The simplices agree on common
faces, as in the triangulation used for odd prime powers.

To define $\Phi$, consider a product vertex whose $X$-vertex
has position $i$ and label $c$, and whose disk vertex $v$ has
position $j$. Its output position is $i+j$. If $v$ is the center,
use label $c$. Otherwise, choose an orbit of labels $O$,
depending only on $i+j$ and $v$, such that
\[
 \langle F(i+j,b),v\rangle\le 0
 \qquad\text{for all }b\in O.
\]
Such an orbit exists: these inner products sum to zero over all
labels and are constant on each orbit because $v$ is fixed by $G$.
Use label $c$ if $O$ is the moving orbit, and use the unique
label in $O$ otherwise. Along each path the output positions
increase from $0$ to $n$, so this defines a simplicial map to $K$.
The map is equivariant, and reshuffling does not change the
inner products used in the construction.

Write $F_\gamma=F\circ\rho_\gamma\circ\Phi$. We claim that on
$X\times\partial D$ we can deform $F_\gamma(x,y)$ to $-y$
without passing through zero. Let $\delta>0$ be the minimum
norm of $F$ on the proper skeleton of $K$, and put
$M=\max_{j,c}\|F(j,c)\|$. Choose the boundary triangulation
with mesh less than $\delta/M$. At a point $(x,y)$ on the
boundary, each disk vertex $v$ used to compute $F_\gamma(x,y)$
is within this distance of $y$. The corresponding test-map
vector has nonpositive inner product with $v$, and hence inner
product less than $\delta$ with $y$. The same is true of their
convex combination. On the other hand, a boundary vertex of
$D$ has position at least $1$. Thus $X\times\partial D$ misses
position $0$ in $K$ and maps into its proper skeleton. It follows
that $\|F_\gamma(x,y)\|\ge\delta$.
Therefore $F_\gamma(x,y)$ is not a positive multiple of
$y$, and the straight-line homotopy to $-y$ avoids zero.

The other boundary faces of $\sigma\times D$ also map into
the proper skeleton. We can therefore take the degree of the
normalized map on $\partial(\sigma\times D)$ and reduce it
modulo $p$. These degrees are unchanged by translating the
word, and give the relative Euler cochain on
$(X/G)\times(D,\partial D)$.

Put $B=X/G$ and $\ell=n-m$, and let $E\to B$ be the bundle
associated to $V$. Over $B\times D$ the test-map bundle is the
direct sum of the pullback of $E$ and the trivial bundle with
fiber $U$. Orient each product cell by taking the orientation
of its facet in $B$ first and that of $D$ second.

On $B\times\partial D$, the section induced by $F_\gamma$ is
homotopic through nonzero sections to $(0,-y)$, and hence to
the restriction of $(g_0(x),-y)$, where $g_0$ is a section
of $E$ that is nonzero on the proper skeleton of $B$. Thus
the two sections determine the same relative Euler class.
For the product section, the degree on a product cell is
the degree of $g_0$ on its facet times the degree
$(-1)^\ell$ of $y\mapsto-y$ on $D$. The relative class is
therefore $(-1)^\ell e(E)\times\operatorname{or}_D$, where
$\operatorname{or}_D$ is the relative orientation class of
$(D,\partial D)$. Under the identification
\[
H^n(B\times D,B\times\partial D;\FF_p)
\cong H^m(B;\FF_p)
\]
given by evaluating on the oriented disk, this is
$(-1)^\ell e(E)$. Finally, a nonzero degree
forces a zero in the product cell, and any simplex containing
such a zero gives a Tverberg partition.
\end{proof}

\begin{proof}[Proof of \cref{prop:affine}]
Apply the rank argument for one cyclic factor to the cochain
of \cref{lem:affine-disk}. For every $\gamma$, at least
$(p/4)^m$ of the $p^m$ rooted words have a nonzero coefficient.
For each such word, some simplex in the corresponding product
cell gives a Tverberg partition after reshuffling.

Choose the shifts $\gamma_j$ independently and uniformly.
Fix a rooted word, a path in the product triangulation, and a
Tverberg partition with its $p$ moving labels assigned to distinct
parts. The path is specified by which $m$ of the $n$ steps
increase the first coordinate, so there are $\binom{n}{m}$ choices.
Since each of the other $r-p$ parts uses at most $d+1$ vertices,
at least $m+1$ vertices must have moving labels.

At each position $j$ assigned a moving label $b_j$, let $i(j)$
be the first coordinate of the path at position $j$. If any
disk simplex gives the prescribed labeling, then necessarily
\[
\gamma_j=b_j-c_{i(j)}.
\]
The path fixes $i(j)$ independently of the disk simplex.
Thus a single set of at least $m+1$ independent shifts is
prescribed, and the probability that any disk simplex works
is at most $p^{-(m+1)}$.

There are $p!\binom{r}{p}$ ways to assign the moving labels to
the parts of a partition. Taking expectations and summing over
rooted words, paths, and assignments, we obtain
\[
 (p/4)^m
 \le p^m\binom{n}{m}\,t_r(f)\,p!\binom{r}{p}\,p^{-(m+1)}.
\]
Rearranging proves the proposition.
\end{proof}

\section{Proof of \cref{thm:main}}\label{sec:full-proof}

We are now ready to prove \cref{thm:main}

\begin{proof}
First suppose that $r$ is a prime power. Put
$N_i=n_1+\cdots+n_i$. Since the $n_i$ grow by a factor of at
least two, we have $N_{i-1}\le N_i/2$ and therefore
$\sum_i N_i\le 2n$. It follows that
\[
S=\prod_{i=1}^k\binom{N_i}{n_i}
\le 2^{\sum_i N_i}\le 4^n.
\]
Using the weaker numerator $(r/4)^n$ in both
\cref{prop:main,prop:main-even}, we obtain
\[
t_r(f)\ge 16^{-n}\frac{r^n}{(r-1)!}
\ge 16^{-n}((r-1)!)^d,
\]
where the last inequality follows from $(r-1)!\le r^{r-1}$.

Now suppose that $f$ is affine. By the estimates of Rosser and Schoenfeld
\cite{Rosser1962}*{Theorem~4}, for all sufficiently
large $r$ there is an odd prime $p\le r$ with
$r-p=O(r/\log r)$. By \cref{prop:affine},
bounding the two binomial coefficients by $2^r$ and $2^n$
and using $(p-1)!\le p^{p-1}$ gives
\[
t_r(f)\ge \frac{((p-1)!)^d}{4^m2^{r+n}}.
\]
The ratio $((r-1)!/(p-1)!)^d$ is at most
$r^{d(r-p)}=\exp(O(dr))$. Since $m\le n\le 2dr$,
all losses are bounded by $\exp(O(dr))$ with an absolute
constant. The finitely many smaller values of $r$ are covered
by Tverberg's theorem, after increasing that constant.
\end{proof}

\section{An application to the first selection lemma}\label{sec:selection}

We finish with a topological version of the first selection lemma
obtained from the odd-prime counting bound. As in Matou\v{s}ek's
proof using Tverberg's theorem \cite{Matousek2002}*{Section~9.1}, we
enlarge the parts to have equal size. The count lets us estimate
the probability that the images of independently sampled faces
have a common point. Norin \cite{norin2026sharp} proved the sharp asymptotic
constant; our bound is weaker, but follows directly from the
partition count.

\begin{proof}[Proof of \cref{thm:selection}]
Put $q=d+1$ and let $r$ be an odd prime. By \cref{prop:main},
every continuous map from a simplex with $q(r-1)+1$ vertices
has at least
\[
  L_r=4^{-q(r-1)}((r-1)!)^d
\]
Tverberg partitions, since $(r-1)!\le r^{r-1}$. We may count
only partitions with at most $q$ vertices in each part.
Indeed, for a piecewise linear map in general position, every
Tverberg partition at this vertex count has this property
\cite{Schoeneborn2005}*{Lemmas~2.6--2.8}. Approximate by such
maps and pass to a subsequence with the same family of
partitions; the common-image condition is closed under uniform
convergence.

Draw $qr$ vertices of $\Delta^{N-1}$ independently and uniformly,
with replacement. Regard the draw positions as the vertices of
an auxiliary simplex. Map each position to the vertex drawn
there, extend affinely, and compose with $f$. Apply the count
to the face on the first $q(r-1)+1$ positions. For each partition
counted, use the last $d$ positions to fill the parts up to
size $q$. The images still meet, and deleting these last
positions recovers the original partition. Thus at least $L_r$
of the
\[
  A_r=\frac{(qr)!}{r!(q!)^r}
\]
partitions of the draw positions into blocks of size $q$ have
intersecting images. By exchangeability, if $K_i$ is the image
under $f$ of the face spanned by the vertices drawn in the
$i$-th block of $q$ consecutive draws, then
\[
  \Pr(K_1\cap\cdots\cap K_r\ne\varnothing)
  \ge \frac{L_r}{A_r}
  \ge \frac{1}{r^d}\left(\frac{q!}{4^q q^q}\right)^r.
\]
The last inequality uses $(qr)!/(r!)^q\le q^{qr}$.

Let $\alpha=\max_{z\in\R^d}\Pr(z\in K_1)$. The sets $K_i$ take
values in a fixed finite family: the images of the faces of
$\Delta^{N-1}$ with at most $q$ vertices. Choose a point in each
nonempty intersection of a subfamily, and let $M$ be the number
of points chosen. If the $K_i$ meet, one of these points belongs
to all of them. Since the blocks are independent, it follows that
\[
  \Pr(K_1\cap\cdots\cap K_r\ne\varnothing)\le M\alpha^r.
\]
The number $M$ depends on $f$ and $N$, but not on $r$. Taking
$r$-th roots and letting $r$ tend to infinity through the odd
primes gives $\alpha\ge q!/(4^q q^q)$.

Finally, in an infinite sequence of independent draws, the first
$q$ distinct vertices form a uniform $q$-element subset. They
include every vertex in the first $q$ draws, so the image of
their face contains $K_1$. The point attaining $\alpha$ therefore
belongs to at least the same fraction of the images of the
$d$-dimensional faces.
\end{proof}

\section{Remarks}\label{sec:remarks}

The proof of the topological part of \cref{thm:main} also gives a bound for general equivariant maps.  What we show is that Volovikov's theorem \cite{Volovikov1996}, the extension of Borsuk--Ulam at the core of the proof of the topological Tverberg theorem, can be strengthened.

\begin{theorem}\label{thm:strong-volovikov}
    Let $p$ be a prime, $k, d$ be positive integers, and $r = p^k$.  Let $G = (\zz_p)^k$ and $K = G^{*\big((r-1)(d+1)+1\big)}$.  For $i=1,\dots, k$, let $n_i = (d+1)(p-1)p^{i-1}$ and $S=\binom{(d+1)(r-1)}{n_1,\ldots,n_k}$.  Then, for every continuous, $(\zz_p)^k$-equivariant map
    \[
    g: K \longrightarrow W_r^{\oplus (d+1)},
    \]
    there are at least $\frac{r^{(r-1)(d+1)}}{S\cdot4^{(r-1)(d+1)}}$ different $G$-orbits of facets of $K$ whose image contain a zero.
\end{theorem}

As many results in topological combinatorics and discrete geometry beyond Tverberg's theorem are proved using Volovikov's theorem, \cref{thm:strong-volovikov} might imply an immediate quantitative improvement, depending on how many facets of $K$ can encode the same solution.

The case when $r=p^k$ is an odd prime power is interesting.  The rank factor $(p/4)^n$, after taking logarithms, this is $n \log p - O(dr) = rd \log p - O(dr) = \frac{1}{k} d r\log r - O(dr)$.  Therefore, without the rank argument, or reshuffling count guarantees the existence of at least 
\[
\exp\left(\left(1-\frac{1}{k}\right)dr\log r -O(dr)\right)
\]
Tverberg partitions.  For $k \ge 3$, this improves the leading term know previously.  The important tool is the reduction of labelings in $\FF_p^k$ to the labelings of short words in $\FF_p$ and the count using schedules.  This counting idea follows from the tools used by Turygin \cite{Turygin2007}.

\section*{Disclosure of use of AI}

An LLM was used in the development of this work.  The rank argument for prime $r$ grew out of the work of the authors on exact cases for Sierksma's conjecture.  The LLM was then used to extend the arguments to the level of generality of the current manuscript.  The authors subsequently verified and simplified the proofs of the results, and take responsibility for the arguments presented here.

\bibliography{refref}

\end{document}